\documentclass[11pt]{amsart}
\usepackage[utf8]{inputenc}
\usepackage[T1]{fontenc}
\usepackage[a4paper,margin=2.8cm]{geometry}
\usepackage{amssymb,microtype,graphicx}
\usepackage{xcolor}
\usepackage{hyperref}
\definecolor{linkblue}{rgb}{0,0,0.55}
\hypersetup{colorlinks=true,allcolors=linkblue}
\hypersetup{pdftitle={The Optimal Dispersion Constant of the Unit Square},pdfauthor={Tianyu Huang}}
\newtheorem{theorem}{Theorem}[section]
\newtheorem{lemma}[theorem]{Lemma}
\newtheorem{proposition}[theorem]{Proposition}
\newtheorem{corollary}[theorem]{Corollary}
\numberwithin{equation}{section}
\newcommand{\R}{\mathbb R}
\newcommand{\Z}{\mathbb Z}
\newcommand{\eps}{\varepsilon}
\newcommand{\ph}{\varphi}
\newcommand{\disp}{\operatorname{disp}}
\newcommand{\covol}{\operatorname{covol}}
\newcommand{\ind}{\mathbf 1}
\title{The Optimal Dispersion Constant of the Unit Square}
\author{Tianyu Huang}
\thanks{MIT CSAIL. \textit{E-mail:} \texttt{tianyuh@mit.edu}}
\subjclass[2020]{Primary 52C10; Secondary 11K38, 52C15}
\keywords{dispersion, largest empty box, empty axis-parallel rectangle, golden ratio, golden-ratio lattice}

\begin{document}
\begin{abstract}
Let $\disp(N)$ be the infimum, over all sets of $N$ points of the unit square, of the area of the largest open axis-parallel box in the square that contains none of the points. We show that $N\disp(N)$ tends to $\ph^3/\sqrt5=1.894427\ldots$ as $N\to\infty$, where $\ph=(1+\sqrt5)/2$, and that the sets of $N$ points that axis-parallel squares cut out of a golden-ratio lattice, scaled to the unit square, attain this limit. The upper bound is due to Kritzinger and Wiart, who conjectured that it is optimal. In the whole plane the lower bound means that a set whose empty axis-parallel boxes all have area at most $A$ has asymptotically at least $\ph^3/(\sqrt5A)$ points per unit area. For a lattice this says that the supremum of the areas of its empty boxes is at least $\ph^3/\sqrt5$ times its covolume, a theorem of Lachmann and Wiart; we also prove the analogous inequality for finite unions of translates of a lattice.
\end{abstract}
\maketitle

\section{Introduction}\label{sec:intro}

A \emph{box} is a product $I\times J$ of two nonempty bounded open intervals, and its area is $|I|\,|J|$. A \emph{closed box} is a product of two compact intervals of positive length. A box is \emph{empty} with respect to a set $P\subset\R^2$ if it contains no point of $P$. For a finite set $P\subset[0,1]^2$ and an integer $N\ge0$ put
\begin{align*}
\disp(P)&=\sup\{\text{area of }B:\ B\subset[0,1]^2\text{ is an empty box}\},\\
\disp(N)&=\inf\{\disp(P):\ P\subset[0,1]^2,\ |P|=N\}.
\end{align*}
The number $\disp(P)$, the area of the largest empty box, is the \emph{dispersion} of $P$, and $\disp(N)$ is the least dispersion that $N$ points can have, up to an arbitrarily small error. The dispersion was studied by Rote and Tichy \cite[Proposition~3.1]{RT}. Dumitrescu and Jiang proved that $\disp(N)\ge5/(4(N+5))$ \cite[proof of Theorem~1]{DJ1}, and in \cite[Lemma~1]{DJ2} an inequality which implies that the limit
\[
c_2=\lim_{N\to\infty}N\disp(N)
\]
exists; see \cite[Section~1]{BC} for the deduction. The best published bounds were
\begin{equation}\label{eq:gamma}
1.50476\le c_2\le\gamma:=\frac{\ph^3}{\sqrt5}=1+\frac2{\sqrt5}=1.894427\ldots,\qquad\ph=\frac{1+\sqrt5}2 .
\end{equation}
The lower bound is due to Bukh and Chao \cite[Theorem~3]{BC}, and an unpublished manuscript of Yu and Sun \cite{YS} states $c_2\ge1.5059$. The upper bound is due to Kritzinger and Wiart \cite[Theorem~4]{KW}, who modified the Fibonacci lattices. The \emph{Fibonacci lattice} is the $F_m$-point set $\{(k/F_m,\{kF_{m-2}/F_m\}):0\le k<F_m\}$, $m\ge3$, where $F_1=F_2=1$, $F_m=F_{m-1}+F_{m-2}$, and $\{t\}$ is the fractional part of $t$. They wrote: ``we conjecture that $\ph^3/\sqrt5$ is optimal'' \cite[Section~5]{KW}. This conjecture concerns the lower limit of $N\disp(N)$, which equals $c_2$. They use half-open boxes and allow repeated points, which changes neither $\disp(P)$ nor $\disp(N)$. We prove the conjecture.

A \emph{lattice} in the plane is the set of all integer combinations of two linearly independent vectors, and its \emph{covolume} is the area of the parallelogram spanned by these vectors. The lattice $\Lambda$ in the next theorem is spanned by $(1,1)$ and $(\ph,1-\ph)$.

\begin{theorem}\label{thm:main}
Let $\Lambda=\{(m+n\ph,\,m+n(1-\ph)):m,n\in\Z\}$.
\begin{enumerate}
\item[(i)] $\displaystyle\lim_{N\to\infty}N\disp(N)=\frac{\ph^3}{\sqrt5}$.
\item[(ii)] For every $N\ge1$ there is an open axis-parallel square that contains exactly $N$ points of $\Lambda$. For each $N$ choose such a square, and let $P_N\subset[0,1]^2$ be the image of these $N$ points under the scaling and translation that maps the square onto $(0,1)^2$. Then
\[
\lim_{N\to\infty}N\disp(P_N)=\frac{\ph^3}{\sqrt5}=\lim_{N\to\infty}N\disp(N) .
\]
\end{enumerate}
\end{theorem}

We call every affine lattice $c\Lambda+u$, with $c>0$ and $u\in\R^2$, a \emph{golden-ratio lattice}. Since the squares in (ii) are arbitrary, the sets $P_N$ in (ii) are exactly the $N$-point sets that golden-ratio lattices have in common with $(0,1)^2$.

Part (i) determines the constant $c_2$ for open axis-parallel boxes in the unit square, and part (ii) says that golden-ratio lattices are asymptotically optimal. The new part of (i) is the lower bound $c_2\ge\gamma$. As to (ii), a theorem of Lachmann and Wiart \cite[Theorem~5.1]{LW} contains the fact that the supremum of the areas of the empty boxes of $\Lambda$ is $\ph^3$; we include a short proof. Kritzinger and Wiart \cite[Section~5]{KW} report an unpublished result of Lachmann: the points of a rotated copy of $\Z^2$, which is $\Lambda$ up to a scaling of each axis, in $[0,R]^2$ give the same limit as $R\to\infty$. Lachmann and Wiart also remark, without a written proof, that $|P|\disp(P)\to\ph^3/\sqrt5$ as $n\to\infty$ if $P$ consists of the points in $[0,1]^2$ of a copy of $\Lambda$ scaled such that $|P|$ is roughly $n$ \cite[Section~1]{LW}. New in part (ii) are the sets with exactly $N$ points for every $N$, a complete proof for these sets, and the optimality, which follows from the lower bound in (i).

\begin{figure}[ht]
\centering
\includegraphics{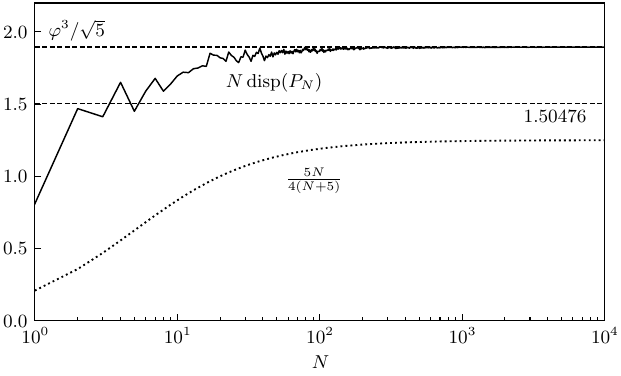}
\caption{The product $N\disp(P_N)$ for $1\le N\le10^4$ (solid line), where the square in Theorem~\ref{thm:main}~(ii) is the largest square $(\sqrt2,\sqrt2+R)\times(0,R)$ that contains exactly $N$ points of~$\Lambda$. The dashed lines show the limit $\ph^3/\sqrt5$ and the earlier lower bound $1.50476$ for $c_2$ in~\eqref{eq:gamma}. The dotted line shows the lower bound $5N/(4(N+5))$ for $N\disp(N)$ of Dumitrescu and Jiang. The scale of $N$ is logarithmic.}
\label{fig:golden}
\end{figure}

Figure~\ref{fig:golden} shows $N\disp(P_N)$ for one choice of the squares, together with the limit and the earlier lower bounds.

The lower bound has the following consequences in the whole plane.

\begin{theorem}\label{thm:plane}
Let $0<A<\infty$ and $\eps>0$. There is $R_0=R_0(A,\eps)$ with the following property. If $P\subset\R^2$ is a set such that every empty box has area at most $A$, then every closed axis-parallel square of side $R\ge R_0$ contains at least $(\gamma-\eps)R^2/A$ points of $P$.
\end{theorem}

\begin{theorem}\label{thm:periodic}
Let $\Gamma\subset\R^2$ be a lattice without nonzero vectors on the coordinate axes, let $F\subset\R^2$ be finite and nonempty, and suppose that every empty box of $F+\Gamma$ has area at most $A<\infty$. Then
\begin{equation}\label{eq:periodic}
\frac{\ph^3}{\sqrt5}\,\covol(\Gamma)\le A\,|F| .
\end{equation}
Equality holds for $\Gamma=\Lambda$, $F=\{0\}$ and $A=\ph^3$, a value of $A$ that satisfies the hypothesis for $\Lambda$ (Lemma~\ref{lem:lattice}).
\end{theorem}

If $\Gamma$ has a nonzero vector on a coordinate axis, then $F+\Gamma$ lies on a discrete family of parallel lines, there are empty boxes of arbitrarily large area, and no finite $A$ exists. For $|F|=1$, Theorem~\ref{thm:periodic} is due to Lachmann and Wiart \cite[Theorem~5.1]{LW}, who showed that $\Lambda$ has the least ratio of the largest empty box to the covolume among all lattices of the plane. The same constant $\gamma$ occurs in a theorem of Graham and van Lint on the gaps of the sequence $n\theta$ modulo~$1$. For irrational $\theta$ let $d_\theta(m)$ be the largest of the $m+1$ gaps into which the points $\{j\theta\}$, $1\le j\le m$, divide $[0,1]$. Graham and van Lint \cite[Theorem~2]{GL} showed that $\inf_\theta\limsup_{m\to\infty}m\,d_\theta(m)=\gamma$. Sarnak conjectured that $\sup_{m\ge1}m\,d_\theta(m)$ is least for $\theta=\ph$, Mozzochi \cite[Theorem~5]{M} showed $\sup_{m\ge1}m\,d_\ph(m)=\gamma$, which together with the theorem of Graham and van Lint proves this conjecture, and Ridley \cite{R} gave another proof of it. Dumitrescu and Tkadlec \cite[Lemma~8 and proof of Theorem~6]{DT} use the lattice spanned by $(1,\ph)$ and $(\ph,-1)$, which is the image of $\Lambda$ under the linear map $(x,y)\mapsto(x,\ph y)$. They showed that its empty boxes have area at most $\ph^4$, so that, for every $K>0$, a suitably scaled copy of it meets every closed box of area at least $K$ and has asymptotic density $\gamma/K$. A box of area greater than $K$ contains a closed box of area at least $K$, so every empty box of a set that meets all these closed boxes has area at most $K$. Theorem~\ref{thm:plane} shows that this asymptotic density is optimal: for every $\eps>0$, every closed axis-parallel square of side $R\ge R_0(K,\eps)$ contains at least $(\gamma-\eps)R^2/K$ points of such a set.

In Theorem~\ref{thm:periodic} the points may be regarded as points of the torus $\R^2/\Gamma$, but the boxes are boxes of the plane, of any size. For the torus $\R^2/\Z^2$, that is, the unit square with opposite sides identified, and boxes with sides at most $1$ that may wrap around the identified sides, the constant is different: every set of $N\ge2$ points has an empty box of area at least $2/N$ by a theorem of Ullrich \cite[Theorem~1]{U}, and Breneis and Hinrichs \cite[Theorem~2]{BH} showed that equality holds for the Fibonacci lattices. For the limit $c_d$ that corresponds to $c_2$ for points in $[0,1]^d$ and products of $d$ open intervals, Wengiel \cite[Theorem~1.6]{W} recently proved $c_d\le2d\log d+Cd\log\log(3d)$ with an absolute constant $C$, a result on the order of $c_d$ for large $d$.

The proof of Theorem~\ref{thm:main} also gives a rate of convergence. Throughout the paper, $\log$ is the natural logarithm.

\begin{corollary}\label{cor:rate}
For every integer $N\ge2$,
\[
\frac\gamma{N+1}\le\gamma-N\disp(N)\le\frac{14}{\log N} .
\]
The first inequality also holds for $N=1$.
\end{corollary}

The first inequality says that $(N+1)\disp(N)\le\gamma$. For $N\ge2$ it follows from the inequality $(N+1)\disp(N)\le c_2$, which is contained in \cite[Lemma~1]{DJ2}, and from the upper bound in~\eqref{eq:gamma}. We include a direct proof, which averages over the translates of a golden-ratio lattice. The second inequality is new. It is of interest only for large $N$, because $14/\log N>\gamma$ for $N\le1600$.

The upper bound in Theorem~\ref{thm:main} reduces to two statements on $\Lambda$: every box of area greater than $\ph^3$ contains a point of $\Lambda$ (Lemma~\ref{lem:lattice}), and a square of side $R$ that contains $N$ points of $\Lambda$ satisfies $\sqrt5\,N\le(R+3)^2$ (Lemma~\ref{lem:golden}). The lower bound reduces to Proposition~\ref{prop:core}, an inequality between $N$ and the area $a$ of the largest empty box of $N$ points. To prove it, we move a horizontal strip of height $s$ upwards and consider the pairs of points that are neighbours, by abscissa, among the points of the strip. Two such points lie on the left and on the right side of an empty box, so the width of this box is at most $a$ divided by its height. Lemma~\ref{lem:life} determines for which positions of the strip two points are neighbours. Lemma~\ref{lem:counts} gives three inequalities. The gaps between neighbours fill almost the whole width of the square, a strip has no more neighbouring pairs than points, and at most $3N$ distinct pairs become neighbours during a sweep at fixed height $s$. We integrate the three inequalities over $2a\le s\le1$ with the weight $ds/s$. For each pair, the integral over its full range of heights depends only on $v/H$, $D/H$, $U/H$ and is nonpositive by Lemma~\ref{lem:kernel} and Proposition~\ref{prop:pair}. After truncation to $[2a,1]$, only pairs with $v<2a<H$ can contribute positively. Lemma~\ref{lem:counts} bounds their number by $3N$. This gives the constant $\ph^3/\sqrt5$. Corollary~\ref{cor:rate} follows from Proposition~\ref{prop:core} and Lemma~\ref{lem:lattice}. Theorem~\ref{thm:plane} follows from Theorem~\ref{thm:main} by scaling, and Theorem~\ref{thm:periodic} follows from Theorem~\ref{thm:plane} by counting the points in large squares. The value $\ph^3/\sqrt5$ is that of~\cite{KW}, and the lattice $\Lambda$ and the statement of Lemma~\ref{lem:lattice} are as in~\cite{LW}. The counting of pairs in Section~\ref{sec:pairs}, the inequality for one pair in Section~\ref{sec:ineq} and Proposition~\ref{prop:core} are new.

We add a remark on applications. A largest empty rectangle is sought when a rectangular facility has to be placed in a region with forbidden places, or when a rectangular piece has to be cut out of a metal sheet with defective spots \cite[Section~1]{DJ1}. The dispersion of a finite nonempty set $P\subset[0,1]^2$ is also a lower bound for its \emph{discrepancy} with respect to boxes, the supremum over all boxes in $[0,1]^2$ of the difference, in absolute value, between the area of the box and the proportion of the points of $P$ in it; the discrepancy is connected to the worst case error of numerical integration \cite[Section~1]{U}. Theorem~\ref{thm:main} gives the least possible dispersion of $N$ points up to a factor that tends to~$1$, and point sets that attain it.

By Corollary~\ref{cor:rate}, the difference $\ph^3/\sqrt5-N\disp(N)$ is at least a constant times $1/N$ and at most a constant times $1/\log N$. Its order as $N\to\infty$ is open. The corresponding limit $c_3$ for points in $[0,1]^3$ is not known. The general bound in \cite[Theorem~3]{BC} gives $c_3\ge2.2127$. Lachmann and Wiart \cite[Section~7]{LW} found the ratio $3.38423\ldots$ of the largest empty box to the covolume for a lattice that comes from the cubic field $\mathbb Q(2\cos(\pi/7))$, and conjectured that it is the least ratio among all lattices in~$\R^3$.
\section{Pairs of neighbours in a strip}\label{sec:pairs}

Throughout the paper, $\ph$ and $\gamma$ are as in \eqref{eq:gamma}, and
\[
\kappa=\frac1\gamma=\frac{\sqrt5}{\ph^3}=5-2\sqrt5,\qquad\rho=\ph^{-3}=\sqrt5-2 .
\]
The abscissa and the ordinate of a point $z$ are $x(z)$ and $y(z)$.

We call a finite set $P\subset(0,1)^2$ \emph{generic} if its points have distinct abscissae and distinct ordinates.

\begin{lemma}\label{lem:generic}
Let $P\subset[0,1]^2$ be finite and $\eps>0$. There is a generic set $P'$ with $|P'|=|P|$ and $\disp(P')\le\disp(P)+\eps$.
\end{lemma}

\begin{proof}
For $0<\tau<\frac18$ let $f_\tau(x,y)=(\tau+(1-4\tau)x+\tau y,\ \tau+(1-4\tau)y+\tau x)$. Then $f_\tau([0,1]^2)\subset[\tau,1-2\tau]^2$, and $f_\tau$ moves every coordinate of a point of $[0,1]^2$ by at most $4\tau$. If $z\ne z'$ are points of $P$, then the difference of the abscissae of $f_\tau(z)$ and $f_\tau(z')$ is
\[
(1-4\tau)(x(z)-x(z'))+\tau(y(z)-y(z')),
\]
a nonzero polynomial in $\tau$ of degree at most $1$; the same holds for the ordinates. Hence $P'=f_\tau(P)$ is generic with $|P'|=|P|$ for all but finitely many $\tau$. Let $B_0$ be an empty box of $P'$ in $[0,1]^2$ with sides $l,l'$. If $l,l'>8\tau$, remove from $B_0$ a margin of width $4\tau$ on each side. The remaining box contains no point of $P$, so
\[
\disp(P)\ge(l-8\tau)(l'-8\tau)\ge ll'-16\tau .
\]
Otherwise $ll'\le8\tau$. Choose $\tau\le\eps/16$.
\end{proof}

\subsection*{Setting}
In the rest of this section, $P$ is a generic set, $|P|=N\ge1$, and $a>0$ is such that every empty box of $P$ in $[0,1]^2$ has area at most $a$.

An ordered pair $e=(z,z')$ of points of $P$ with $x(z)<x(z')$ is called \emph{admissible} if no point of $P$ with abscissa in $(x(z),x(z'))$ has its ordinate between $y(z)$ and $y(z')$. Let $E$ be the set of all admissible pairs. Unless otherwise stated, a pair means an element of $E$. For $e=(z,z')\in E$ let $y_1<y_2$ be the two ordinates $y(z),y(z')$, and let $P_e$ be the set of points of $P$ with abscissa in $(x(z),x(z'))$. Put
\begin{gather*}
b=\max\bigl(\{0\}\cup\{y(\zeta):\zeta\in P_e,\ y(\zeta)<y_1\}\bigr),\qquad
t=\min\bigl(\{1\}\cup\{y(\zeta):\zeta\in P_e,\ y(\zeta)>y_2\}\bigr),\\
w=x(z')-x(z),\quad v=y_2-y_1,\quad D=y_1-b,\quad U=t-y_2,\quad H=v+D+U=t-b .
\end{gather*}
All five numbers $w,v,D,U,H$ are positive, and $H\le1$. They depend on $e$, which we do not show in the notation. The box $(x(z),x(z'))\times(b,t)$ lies in the square, because $b\ge0$ and $t\le1$, and it contains no point of $P$. Hence
\begin{equation}\label{eq:wH}
wH\le a .
\end{equation}

For $s>0$ and $\eta\in\R$ consider the strip $\Sigma(\eta,s)=\{\eta<y\le\eta+s\}$, which need not lie in the square. Two points of $P$ in it are \emph{neighbours} in $\Sigma(\eta,s)$ if no point of $P$ in the strip has its abscissa strictly between theirs. For $s>0$ and $e\in E$ put
\[
I_e(s)=\bigl[\max(b,y_2-s),\ \min(y_1,t-s)\bigr),\qquad
T_e(s)=\max\bigl(0,\min(D,\,U,\,s-v,\,H-s)\bigr),
\]
where $I_e(s)=\emptyset$ if the left end is not smaller than the right end.

\begin{lemma}\label{lem:life}
Let $s>0$.
\begin{enumerate}
\item[(i)] $I_e(s)\subset[0,1-s)$ and $|I_e(s)|=T_e(s)$. In particular, $I_e(s)\ne\emptyset$ if and only if $v<s<H$.
\item[(ii)] Let $\eta\in[0,1-s)$. Two points of $P$, written with the smaller abscissa first, are neighbours in $\Sigma(\eta,s)$ if and only if they form an admissible pair $e\in E$ with $\eta\in I_e(s)$. We then call $e$ a \emph{neighbouring pair} in $\Sigma(\eta,s)$.
\end{enumerate}
\end{lemma}

\begin{proof}
(i) The inclusion follows from $b\ge0$ and $t\le1$. The four differences between an upper and a lower bound are $y_1-b=D$, $t-s-(y_2-s)=U$, $y_1-(y_2-s)=s-v$ and $t-s-b=H-s$. Since $D,U>0$, their minimum is positive if and only if $v<s<H$.

(ii) Let $z,z'\in P$ with $x(z)<x(z')$, let $y_1<y_2$ be the two ordinates $y(z),y(z')$ in increasing order, and let $P_e$ be the set of points of $P$ with abscissa in $(x(z),x(z'))$. The two points lie in $\Sigma(\eta,s)$ if and only if $y_2-s\le\eta<y_1$. In this case they are neighbours if and only if every $\zeta\in P_e$ has $y(\zeta)\le\eta$ or $y(\zeta)>\eta+s$. Since $[y_1,y_2]\subset(\eta,\eta+s]$, this means that $e=(z,z')\in E$, $b\le\eta$ and $t>\eta+s$; here we use $0\le\eta$ and $\eta+s<1$ for the cases $b=0$ and $t=1$.
\end{proof}

\begin{lemma}\label{lem:counts}
For $s>0$ let $E_s=\{e\in E:\ v<s<H\}$. Then
\begin{align}
\sum_{e\in E}T_e(s)&\le Ns&&(s>0),\label{eq:alive}\\
\sum_{e\in E}w\,T_e(s)&\ge(1-s)\Bigl(1-\frac{2a}s\Bigr)&&(2a\le s\le1),\label{eq:cover}\\
|E_s|&\le3N&&(s>0).\label{eq:births}
\end{align}
\end{lemma}

\begin{proof}
We first prove \eqref{eq:alive}. By Lemma~\ref{lem:life}, the number of $e$ with $\eta\in I_e(s)$ is $0$ or the number of neighbouring pairs in $\Sigma(\eta,s)$. The latter is at most $|P\cap\Sigma(\eta,s)|$: since the points of $P$ have distinct abscissae, a strip containing $m$ points has exactly $\max\{m-1,0\}$ neighbouring pairs. Integrating over $\eta$ gives $\sum_eT_e(s)\le\sum_{\zeta\in P}s=Ns$.

We next prove \eqref{eq:cover}. For $s=1$ both sides are $0$, because $H\le1$. Let $s<1$ and $\eta\in[0,1-s)$. If $P\cap\Sigma(\eta,s)\ne\emptyset$, let $x_-\le x_+$ be the least and the greatest abscissa of its points. The boxes $(0,x_-)\times(\eta,\eta+s)$ and $(x_+,1)\times(\eta,\eta+s)$ contain no point of $P$. So $x_-\le a/s$ and $1-x_+\le a/s$, and the sum of $w$ over the neighbouring pairs is
\[
x_+-x_-\ge1-\frac{2a}s .
\]
If $P\cap\Sigma(\eta,s)=\emptyset$, then $(0,1)\times(\eta,\eta+s)$ contains no point of $P$, so $s\le a$, which is excluded by $s\ge2a>a$. Integrating over $\eta\in[0,1-s)$ and using Lemma~\ref{lem:life}, we obtain \eqref{eq:cover}.

Finally, we prove \eqref{eq:births}. Let $e=(z,z')\in E_s$. There are two cases, according to whether some point of $P_e$ has its ordinate in $(y_2-s,y_1)$.
\begin{enumerate}
\item[(1)] There is no such point. Then $z$ and $z'$ are neighbours in the strip $\Sigma(y_2-s,s)=\{y_2-s<y\le y_2\}$. Indeed, both lie in it because $v<s$, and a point of $P_e$ in it would have its ordinate in $(y_2-s,y_1)$, since no point of $P_e$ has its ordinate in $[y_1,y_2]$. This strip may reach below the square. It is determined by the upper point of $e$, that is, the one of $z,z'$ with the greater ordinate, which may be the left or the right point of $e$. Since a point has at most one neighbour on each side in a given strip, at most two pairs $e$ of this kind have the same upper point, and there are at most $2N$ of them.
\item[(2)] There is such a point. Let $\zeta$ be the one with the greatest ordinate, so that $y(\zeta)=b>y_2-s$. Then $z$ and $z'$ are neighbours in $\Sigma(b,s)$. Indeed, both lie in it because $b<y_1$ and $y_2<b+s$, and every point of $P_e$ has its ordinate at most $b$ or at least $t$, where $t>b+s$ because $s<H$. The point $\zeta$ determines this strip, and $e$ is the neighbouring pair in it whose abscissae enclose $x(\zeta)$. Hence there are at most $N$ such pairs.
\end{enumerate}
Adding the two numbers gives \eqref{eq:births}.
\end{proof}

We shall use Lemma~\ref{lem:counts} for $2a\le s\le1$, where $a$ is at most a constant times $1/N$. The proof of \eqref{eq:cover} also gives
\[
(1-s)\Bigl(1-\frac{2a}s\Bigr)\le\sum_{e\in E}w\,T_e(s)\le1-s .
\]
Thus, as $s\to0$ and $a/s\to0$, we have
\begin{equation}\label{eq:three}
\sum_{e\in E}w\,T_e(s)=1-o(1),\qquad\sum_{e\in E}\frac{T_e(s)}s\le N,\qquad|E_s|\le3N .
\end{equation}
The first relation says that the gaps between neighbours fill almost the whole width of the square on average. The second follows from the fact that a strip has no more neighbouring pairs than points. To understand the third, let the strip move upwards from far below the square. A point entering at the top creates at most two new adjacencies, and a point leaving at the bottom creates at most one.

\section{The inequality for one pair}\label{sec:ineq}

The constants of this section come from the lattice $\Lambda$ of Theorem~\ref{thm:main}. Put $\psi=1-\ph=-\ph^{-1}$, so that $\Lambda=\{(m+n\ph,\,m+n\psi):m,n\in\Z\}$. The box
\[
B=(0,\ph)\times(-\ph,1)
\]
has area $\ph(1+\ph)=\ph^3$ and contains no point of $\Lambda$. Indeed, the abscissa and the ordinate of a point of $\Lambda$ differ by $n\sqrt5$, and for a point of $B$ this difference lies in $(-1,2\ph)$, so $n=0$ or $n=1$. For $n=0$ the abscissa gives $0<m<\ph$, so $m=1$, and the ordinate is $1$. For $n=1$ the abscissa gives $-\ph<m<0$, so $m=-1$, and the ordinate is $-1+\psi=-\ph$. In both cases the point is not in $B$. The points $(0,0)$ and $(\ph,\psi)$ of $\Lambda$ lie on the left and on the right side of $B$, the point $(1,1)$ lies on its upper side, and the point $(\ph^{-1},-\ph)$ on its lower side. These four points play the roles of $z$, $z'$ and of the points of ordinates $t$ and $b$ in Section~\ref{sec:pairs}. Using the notation of Section~\ref{sec:pairs} with $b=-\ph$ and $t=1$, without truncation at the boundaries of the unit square, we obtain
\[
v=\ph^{-1},\quad D=U=1,\quad H=\ph^{-1}+2=\ph^2,\quad\frac{v+D}H=\frac{v+U}H=\ph^{-1},\quad\frac vH=\ph^{-3}=\rho .
\]
The inequality for one pair, Proposition~\ref{prop:pair}, has the form $G(p,q,r)\le0$ with the function $G$ defined below, which contains two constants $\alpha$ and $\beta$. Since $\Lambda$ attains the constant $\gamma$, heuristically, this inequality must not lose anything for this configuration if the proof is to give $\gamma$. This suggests choosing $\alpha$ and $\beta$ such that equality holds at $(p,q,r)=(\ph^{-1},\ph^{-1},\rho)$. On the line $p=q$ the inequality reads $h(r)\le0$ with the function $h$ of Step~3 below, and equality at the interior point $r=\rho$ requires $h(\rho)=h'(\rho)=0$. The first equation is $\alpha+3\beta=\kappa$, and the second one then gives $\alpha$. So let
\begin{equation}\label{eq:alphabeta}
\alpha=\frac{12\log\ph-2\sqrt5}{5+\sqrt5},\qquad\beta=\frac{\kappa-\alpha}3,\qquad\text{so that}\quad\alpha+3\beta=\kappa .
\end{equation}
From $\ph=(1+\rho)/(1-\rho)$ we have $\log\ph=2\sum_{j\ge0}\rho^{2j+1}/(2j+1)$, hence
\[
0.4809<2\rho+\tfrac23\rho^3<\log\ph<2\rho+\frac{2\rho^3}{3(1-\rho^2)}<0.4815
\]
and
\begin{equation}\label{eq:numbers}
0.179<\alpha<0.181,\qquad0.115<\beta<0.117 .
\end{equation}
On the set
\[
\Omega=\{(p,q,r):\ 0<r\le1,\ p\ge r,\ q\ge r,\ p+q=1+r\}
\]
we define
\[
G(p,q,r)=r\log r-p\log p-q\log q-\alpha\log\frac{pq}r-\beta\log\frac1r .
\]

\begin{lemma}\label{lem:kernel}
Let $v,D,U>0$, $H=v+D+U$, and $T(s)=\max(0,\min(D,U,s-v,H-s))$. Put
\begin{equation}\label{eq:k}
k(s)=\frac{T(s)}{Hs}-\alpha\frac{T(s)}{s^2}-\frac\beta s\,\ind_{(v,H)}(s)\qquad(s>0).
\end{equation}
Then $\int_0^\infty k(s)\,ds=G(p,q,r)$ with $p=(v+D)/H$, $q=(v+U)/H$, $r=v/H$, and $(p,q,r)\in\Omega$.
\end{lemma}

\begin{proof}
We have $(v+D)+(v+U)=H+v$, that is, $p+q=1+r$. The function $T$ vanishes outside $(v,H)$. With $u_+=\max(u,0)$ for $u\in\R$,
\begin{equation}\label{eq:trap}
T(s)=(s-v)_+-(s-v-D)_+-(s-v-U)_+\qquad(v\le s\le H).
\end{equation}
For $0<c\le H$ we have
\[
\int_c^H\frac{s-c}s\,ds=H-c-c\log\frac Hc,\qquad\int_c^H\frac{s-c}{s^2}\,ds=\log\frac Hc-1+\frac cH .
\]
By \eqref{eq:trap}, $T$ is a combination of three functions $(s-c)_+$ with $c=rH$, $pH$, $qH$. Because of $p+q=1+r$ the terms without logarithms cancel, and
\[
\int_v^H\frac{T(s)}{Hs}\,ds=r\log r-p\log p-q\log q,\qquad
\int_v^H\frac{T(s)}{s^2}\,ds=\log\frac{pq}r .
\]
Finally $\int_v^Hds/s=\log(1/r)$.
\end{proof}

\begin{proposition}\label{prop:pair}
$G(p,q,r)\le0$ for all $(p,q,r)\in\Omega$.
\end{proposition}

\begin{proof}
By symmetry we may assume $p\le q$. Fix $r$, write $\sigma=1+r\in(1,2]$ and $q=\sigma-p$, and consider $g(p)=G(p,\sigma-p,r)$ on $[r,\sigma/2]$.

\emph{Step 1: reduction to $p=r$ and $p=q$.} With $\mu=pq$ we compute
\[
g'(p)=\log\frac qp-\frac\alpha p+\frac\alpha q,\qquad
g''(p)=\frac{\alpha\sigma^2-(\sigma+2\alpha)\mu}{\mu^2}.
\]
As $p$ increases to $\sigma/2$, $\mu$ increases to $\sigma^2/4$, so the numerator of $g''$ decreases, and its last value is
\[
\sigma^2\Bigl(\frac\alpha2-\frac\sigma4\Bigr)<0,
\]
because $\alpha/2<0.1$ and $\sigma/4>0.25$. Hence there is $p_1\in[r,\sigma/2]$ such that $g$ is convex on $[r,p_1]$ and concave on $[p_1,\sigma/2]$. Since $g'(\sigma/2)=0$, $g$ is nondecreasing on $[p_1,\sigma/2]$. Therefore $g(p)\le\max(g(r),g(\sigma/2))$, and it suffices to show that both values are at most $0$.

\emph{Step 2: $p=r$.} Here $q=1$, and $g(r)=\beta\log r\le0$.

\emph{Step 3: $p=q$.} We show that the function
\[
h(r)=g(\sigma/2)=-(1+r+2\alpha)\log\frac{1+r}2+(r+\alpha+\beta)\log r\qquad(0<r\le1)
\]
is nowhere positive. We have
\begin{align*}
h'(r)&=\log r-\log\frac{1+r}2-\frac{2\alpha}{1+r}+\frac{\alpha+\beta}r,\qquad
h''(r)=\frac{M(r)}{r^2(1+r)^2},\\
M(r)&=(1+\alpha-\beta)r^2+(1-2\alpha-2\beta)r-(\alpha+\beta) .
\end{align*}
By \eqref{eq:numbers}, the quadratic polynomial $M$ has a positive leading coefficient, $M(0)<0$ and $M(1)=2-2\alpha-4\beta>0$. Hence there is $r_1\in(0,1)$ such that $h''<0$ on $(0,r_1)$ and $h''>0$ on $(r_1,1]$. Next we show that $h(\rho)=h'(\rho)=0$. Since $(1+\rho)/2=\ph^{-1}$ and $2\rho=1-\kappa$,
\[
h(\rho)=\log\ph\,\bigl((1+\rho+2\alpha)-3(\rho+\alpha+\beta)\bigr)=\log\ph\,(1-2\rho-\kappa)=0 .
\]
Since $\ph^3\kappa=\sqrt5$, $\alpha+\beta=(\kappa+2\alpha)/3$ and $2\ph^3-3\ph=\ph+2=(5+\sqrt5)/2$,
\[
h'(\rho)=-2\log\ph-\alpha\ph+(\alpha+\beta)\ph^3=-2\log\ph+\frac{\sqrt5}3+\alpha\,\frac{5+\sqrt5}6=0
\]
by \eqref{eq:alphabeta}. Moreover $h(1)=0$. If $r_1\le\rho$, then $h$ would be strictly convex on $[\rho,1]$, and $h(\rho)=h'(\rho)=0$ would give $h(1)>0$. Hence $\rho<r_1$. On $(0,r_1]$ the function $h$ is concave, so its critical point $\rho$ gives $h\le h(\rho)=0$. On $[r_1,1]$ it is convex, so $h\le\max(h(r_1),h(1))\le0$.
\end{proof}

In other words, Proposition~\ref{prop:pair} is the inequality
\begin{equation}\label{eq:pairintro}
r\log r-p\log p-q\log q\le\alpha\log\frac{pq}r+\beta\log\frac1r,\qquad\alpha+3\beta=\frac{\sqrt5}{\ph^3},
\end{equation}
for $(p,q,r)\in\Omega$, and equality holds at $p=q=\ph^{-1}$, $r=\ph^{-3}$, the point that belongs to the box $B$.

\section{Proofs of Theorem~\ref{thm:main} and Corollary~\ref{cor:rate}}\label{sec:lower}

\begin{proposition}\label{prop:core}
Let $P$ be generic, $|P|=N\ge1$, and let every empty box of $P$ in $[0,1]^2$ have area at most $a$, where $0<a\le\frac12$. Put $L=\log\frac1{2a}$. Then
\begin{equation}\label{eq:core}
(1+2a)L-2(1-2a)\le aN\bigl(\kappa L+3\log2\bigr).
\end{equation}
\end{proposition}

\begin{proof}
We use the notation of Section~\ref{sec:pairs}. Let $k_e$ be the function \eqref{eq:k} for the numbers $v,D,U,H$ of $e\in E$. For $2a\le s\le1$, \eqref{eq:cover} and \eqref{eq:wH} give $(1-s)(1-2a/s)\le a\sum_eT_e(s)/H$. Together with \eqref{eq:alive}, \eqref{eq:births}, $\alpha,\beta>0$ and $\alpha+3\beta=\kappa$ we obtain
\[
\sum_{e\in E}k_e(s)\ge\frac{(1-s)(1-2a/s)}{as}-\frac{\alpha N}s-\frac{3\beta N}s=\frac1s\Bigl(\frac{(1-s)(1-2a/s)}a-\kappa N\Bigr).
\]
We integrate over $[2a,1]$. Since
\[
\int_{2a}^1(1-s)\Bigl(1-\frac{2a}s\Bigr)\frac{ds}s=\int_{2a}^1\Bigl(\frac{1+2a}s-1-\frac{2a}{s^2}\Bigr)ds=(1+2a)L-2(1-2a),
\]
it remains to show that
\begin{equation}\label{eq:cut}
\sum_{e\in E}\int_{2a}^1k_e(s)\,ds\le3N\log2 .
\end{equation}
The function $k_e$ vanishes outside $(v,H)$, and $H\le1$. If $2a\le v$, then the integral of $k_e$ in \eqref{eq:cut} is $\int_0^\infty k_e(s)\,ds$, which is at most $0$ by Lemma~\ref{lem:kernel} and Proposition~\ref{prop:pair}. If $2a\ge H$, it is $0$. In the remaining case $v<2a<H$ we use $k_e(s)\le T_e(s)/(Hs)$ and $T_e(s)\le\min(s,H-s)$ for $0<s\le H$, and obtain
\[
\int_{2a}^1k_e(s)\,ds\le\int_0^H\frac{\min(s,H-s)}{Hs}\,ds=\int_0^{H/2}\frac{ds}H+\int_{H/2}^H\Bigl(\frac1s-\frac1H\Bigr)ds=\log2 .
\]
This case occurs for the pairs of $E_{2a}$, and $|E_{2a}|\le3N$ by \eqref{eq:births}.
\end{proof}

The next two lemmas give the upper bound. Recall that $\psi=1-\ph$ and $\Lambda=\{(m+n\ph,\,m+n\psi):m,n\in\Z\}$, a lattice of covolume $\ph-\psi=\sqrt5$.

\begin{lemma}\label{lem:lattice}
Every box of area greater than $\ph^3$ contains a point of $\Lambda$.
\end{lemma}

\begin{proof}
Since $\ph^2=\ph+1$ and $\psi^2=\psi+1$, the linear map $(x,y)\mapsto(\ph x,\psi y)$ sends $(m+n\ph,m+n\psi)$ to $(n+(m+n)\ph,\,n+(m+n)\psi)$, so it maps $\Lambda$ onto itself. It maps a box with sides $l,l'$ to a box with sides $\ph l$, $\ph^{-1}l'$. Applying it or its inverse repeatedly, we may therefore assume that the box is $(x_0,x_0+l)\times(\eta_0,\eta_0+l')$ with $1<l\le\ph$ and $ll'>\ph^3$. Then $l'>\ph^2>1$. The function $l+\ph^3/l$ is decreasing in $l\in[1,\ph]$, so
\[
l+l'>l+\frac{\ph^3}l\ge\ph+\ph^2=\ph^3=2+\sqrt5 .
\]
For $m,n\in\Z$ the point $(m+n\ph,m+n\psi)=(m+n\ph,\,m+n\ph-n\sqrt5)$ lies in the box if and only if
\begin{equation}\label{eq:column}
m+n\ph\in(x_0,x_0+l)\cap(\eta_0+n\sqrt5,\,\eta_0+n\sqrt5+l').
\end{equation}
Since $l,l'>1$, this intersection is an interval of length greater than $1$ if
\[
x_0-\eta_0+1-l'<n\sqrt5<x_0-\eta_0+l-1 .
\]
These bounds differ by $l+l'-2>\sqrt5$, so such an $n$ exists. An open interval of length greater than $1$ contains a point of $n\ph+\Z$, which gives $m$ in \eqref{eq:column}.
\end{proof}

\begin{lemma}\label{lem:golden}
\begin{enumerate}
\item[(i)] For every $N\ge1$ there is $R>0$ such that $(\sqrt2,\sqrt2+R)\times(0,R)$ contains exactly $N$ points of $\Lambda$.
\item[(ii)] Let an open axis-parallel square of side $R$ contain exactly $N\ge1$ points of $\Lambda$, and let $P\subset(0,1)^2$ be their image under the scaling and translation that maps the square onto $(0,1)^2$. Then
\[
\disp(P)\le\frac{\ph^3}{R^2}\qquad\text{and}\qquad\sqrt5\,N\le(R+3)^2 .
\]
\end{enumerate}
\end{lemma}

\begin{proof}
(i) Let $\Lambda_+$ be the set of all $z\in\Lambda$ with $x(z)>\sqrt2$ and $y(z)>0$, and put $\nu(z)=\max(x(z)-\sqrt2,\,y(z))$. A point $z\in\Lambda_+$ lies in $(\sqrt2,\sqrt2+R)\times(0,R)$ if and only if $\nu(z)<R$. For every $X>0$ there is $z\in\Lambda_+$ with $\nu(z)>X$, by Lemma~\ref{lem:lattice} for the box $(\sqrt2+X,\sqrt2+X+3)\times(0,3)$, and only finitely many $z\in\Lambda_+$ have $\nu(z)<X$, by the count of parallelograms in the proof of (ii). Moreover $\nu$ is injective on $\Lambda_+$. Indeed, different points of $\Lambda$ have different abscissae and different ordinates, because $\ph$ is irrational; and $x(z)-\sqrt2=y(z')$ is impossible, because $x(z)-y(z')\in\Z+\Z\ph$ and $\sqrt2\notin\Z+\Z\ph$. So the values of $\nu$ on $\Lambda_+$ are $\nu_1<\nu_2<\dots$, each attained once, and $R=\nu_{N+1}$ has the required property.

(ii) An empty box of $P$ in $[0,1]^2$ corresponds to a box in the square without points of $\Lambda$. The latter has area at most $\ph^3$ by Lemma~\ref{lem:lattice}, which gives the first inequality. For the second one, consider for each of the $N$ points $z$ the parallelogram $\{z+\theta(1,1)+\theta'(\ph,\psi):0\le\theta,\theta'<1\}$. These parallelograms are disjoint and have area $\sqrt5$. Since $1+\ph<3$ and $1-\psi=\ph<3$, they all lie in one square of side $R+3$.
\end{proof}

\begin{proof}[Proof of Theorem~\ref{thm:main}]
The first statement in (ii) is Lemma~\ref{lem:golden}~(i). Let $P_N$ be as in the theorem, and let $R_N$ be the side of the chosen square. By Lemma~\ref{lem:golden}~(ii), $R_N\to\infty$ and
\begin{equation}\label{eq:upper}
N\disp(N)\le N\disp(P_N)\le\frac{N\ph^3}{R_N^2}\le\frac{\ph^3}{\sqrt5}\Bigl(1+\frac3{R_N}\Bigr)^2\longrightarrow\gamma\qquad(N\to\infty).
\end{equation}
In particular $N\disp(N)$ is bounded, so both parts follow if we show that $\ell\ge\gamma$ whenever $N\disp(N)\to\ell$ along a sequence of integers $N\to\infty$.

For $N\ge1$ let $a_N=\disp(N)+N^{-2}$. By the definition of $\disp(N)$ and Lemma~\ref{lem:generic} there is a generic set $P$ of $N$ points with $\disp(P)\le a_N$. Let $N\to\infty$ along such a sequence. Then $Na_N\to\ell$, hence $a_N\to0$, so $a_N\le\frac12$ if $N$ is large, and $L_N=\log(1/(2a_N))\to\infty$. Proposition~\ref{prop:core} with $a=a_N$, divided by $L_N$, gives
\[
1+2a_N-\frac{2(1-2a_N)}{L_N}\le Na_N\Bigl(\kappa+\frac{3\log2}{L_N}\Bigr).
\]
In the limit we obtain $1\le\ell\kappa$, that is, $\ell\ge\gamma$.
\end{proof}

\begin{proof}[Proof of Corollary~\ref{cor:rate}]
\emph{First inequality.} Let $N\ge1$, and let $c>0$ be such that $\sqrt5\,c^2(N+1)>1$. For $u\in\R^2$ let $n(u)$ be the number of points of $c\Lambda+u$ in $[0,1]^2$. The parallelogram $Q=\{\theta c(1,1)+\theta'c(\ph,\psi):0\le\theta,\theta'<1\}$ has area $\sqrt5\,c^2$, and its translates $Q+\lambda$, $\lambda\in c\Lambda$, are disjoint and cover the plane. Since $n(u)$ is the number of $\lambda\in c\Lambda$ with $u+\lambda\in[0,1]^2$,
\[
\int_Qn(u)\,du=\sum_{\lambda\in c\Lambda}\operatorname{area}\bigl([0,1]^2\cap(Q+\lambda)\bigr)=1 .
\]
Hence there is $u\in Q$ with $n(u)\le1/(\sqrt5\,c^2)<N+1$, and then $n(u)\le N$, because $n(u)$ is an integer. Let $P_0$ be the set of the $n(u)$ points of $c\Lambda+u$ in $[0,1]^2$. A box in $[0,1]^2$ that is empty with respect to $P_0$ contains no point of $c\Lambda+u$, so its area is at most $\ph^3c^2$ by Lemma~\ref{lem:lattice}. Let $P$ consist of the points of $P_0$ and of $N-n(u)$ further points of $[0,1]^2$. Every empty box of $P$ is empty with respect to $P_0$, so $\disp(N)\le\disp(P)\le\ph^3c^2$. This holds for every $c$ with $\sqrt5\,c^2>1/(N+1)$, hence $\disp(N)\le\gamma/(N+1)$, which is the first inequality.

\emph{Second inequality.} If $2\le N<16$, then $14/\log N>5>\gamma\ge\gamma-N\disp(N)$. Let $N\ge16$ and $0<\eps\le1/(10N)$, and put $a=\disp(N)+\eps$. As in the proof of Theorem~\ref{thm:main}, there is a generic set of $N$ points whose empty boxes in $[0,1]^2$ have area at most $a$. The first inequality and $\gamma<1.9$ give $a\le2/N\le\frac18$. Hence $L=\log(1/(2a))\ge\log(N/4)$, that is, $\log N\le L+\log4$. The left side of \eqref{eq:core} is at least $L-2$, so Proposition~\ref{prop:core} gives $L-2\le aN(\kappa L+3\log2)$. If $aN\ge\gamma$, then $\gamma-N\disp(N)\le\eps N$. Otherwise we use $\kappa\gamma=1$ and $aN<\gamma$ and obtain
\[
\kappa(\gamma-aN)L=L-\kappa aNL\le2+3aN\log2\le2+3\gamma\log2 ,
\]
so that $(\gamma-aN)L\le\gamma(2+3\gamma\log2)$. Since $0<\gamma-aN<\gamma$, we get
\[
(\gamma-aN)\log N\le(\gamma-aN)(L+\log4)\le\gamma(2+3\gamma\log2+\log4)=13.87\ldots,
\]
and therefore $\gamma-N\disp(N)=\gamma-aN+\eps N\le14/\log N+\eps N$. The second inequality follows if we let $\eps\to0$.
\end{proof}

\section{Sets in the plane and periodic sets}\label{sec:plane}

\begin{proof}[Proof of Theorem~\ref{thm:plane}]
By Theorem~\ref{thm:main} there is an integer $N_0=N_0(\eps)\ge1$ such that $N\disp(N)\ge\gamma-\eps$ for all integers $N\ge N_0$. Let $R_0=\sqrt{A(N_0+1)}$, let $S$ be a closed axis-parallel square of side $R\ge R_0$, and let $N=|P\cap S|$. We may assume that $N$ is finite. Map $S$ affinely onto $[0,1]^2$. The image of $P\cap S$ is a set of $N$ points, and its empty boxes in $[0,1]^2$ come from empty boxes of $P$. Hence $\disp(N)\le A/R^2$. On the other hand, for any $N$ points one of the $N+1$ boxes $(\frac i{N+1},\frac{i+1}{N+1})\times(0,1)$, $0\le i\le N$, is empty, so $\disp(N)\ge1/(N+1)$. Therefore $N\ge R^2/A-1\ge N_0$, and
\[
\frac{NA}{R^2}\ge N\disp(N)\ge\gamma-\eps .\qedhere
\]
\end{proof}

\begin{proof}[Proof of Theorem~\ref{thm:periodic}]
The set $F+\Gamma$ has only finitely many points in $[0,1]^2$, so it has an empty box, and $A>0$. Fix a basis of $\Gamma$. For each $f\in F$, a closed square of side $R>0$ contains at most $(R+C_\Gamma)^2/\covol(\Gamma)$ points of $f+\Gamma$, where $C_\Gamma$ depends only on the basis, because the half-open parallelograms spanned by the basis at these points are disjoint and lie in a square of side $R+C_\Gamma$. With Theorem~\ref{thm:plane} we get for every $\eps>0$ and all large $R$
\[
(\gamma-\eps)\frac{R^2}A\le|F|\,\frac{(R+C_\Gamma)^2}{\covol(\Gamma)}.
\]
Divide by $R^2$, let $R\to\infty$ and then $\eps\to0$. This is \eqref{eq:periodic}.

The lattice $\Lambda$ has covolume $\sqrt5$, and it has no nonzero vector on an axis, because $\ph$ is irrational. By Lemma~\ref{lem:lattice} we can take $A=\ph^3$, and both sides of \eqref{eq:periodic} are equal to $\ph^3$.
\end{proof}

\subsection*{Acknowledgement}
The proofs and the text were developed with assistance from Claude (Anthropic). The author has checked them and takes full responsibility for the content.

\bibliographystyle{amsplain}
\bibliography{references}
\end{document}